\documentclass[10pt]{amsart}
\IfFileExists{baskervald.sty}{\usepackage{baskervald}}{}
\usepackage[english]{babel}
\usepackage{url}
\usepackage[hmargin=3.3cm,vmargin=3.5cm]{geometry}
\usepackage{xcolor}
\usepackage{amsmath}
\usepackage[pdfusetitle]{hyperref}
\usepackage[noabbrev,capitalize]{cleveref}
\hypersetup{
	colorlinks,
	linkcolor=black,
	linkbordercolor={0 0 0},
	citecolor=black,
	urlcolor=black
}
\usepackage{amsthm}
\usepackage{amssymb}
\usepackage{mathtools}
\usepackage[shortlabels]{enumitem}
\usepackage{euscript}
\renewcommand{\mathcal}{\EuScript}
\swapnumbers
\theoremstyle{plain}
\makeatletter
\def\swappedhead#1#2#3{%
	\thmnumber{\@upn{\the\thm@headfont#2\@ifnotempty{#1}{.~}}}%
	\thmname{#1}%
	\thmnote{ {\the\thm@notefont(#3)}}}
\makeatother
\newtheorem{thm}{Theorem}[subsection]
\newtheorem{lem}[thm]{Lemma}
\newtheorem{prop}[thm]{Proposition}
\newtheorem{cor}[thm]{Corollary}
\theoremstyle{definition}
\newtheorem{rem}[thm]{Remark}
\newtheorem{para}[thm]{}
\crefname{para}{\S}{\S\S}\crefname{thm}{Theorem}{Theorems}\crefname{lem}{Lemma}{Lemmas}
\crefname{prop}{Proposition}{Propositions}\crefname{cor}{Corollary}{Corollaries}\crefname{rem}{Remark}{Remarks}
\numberwithin{equation}{section}
\newcommand{\Q}{\mathbf{Q}}
\newcommand{\Z}{\mathbf{Z}}
\newcommand{\D}{\mathcal D}
\title[Goldfeld's conjecture implies simultaneous non-vanishing]{Goldfeld's conjecture implies simultaneous non-vanishing}
\author{Adrian Diaconu}
\address{School of Mathematics \\
127 Vincent Hall \\ 206 Church St.\ SE \\ Minneapolis MN 55455 \\ USA }
\email{cad@umn.edu}

\begin{document}

\begin{abstract}
Let $E_1,E_2$ be elliptic curves over $\Q$. We show that the rank-zero density form of Goldfeld's conjecture implies simultaneous non-vanishing of $L(E_1^{(d)},1)$ and $L(E_2^{(d)},1)$ for almost all quadratic twists at which both root numbers are $+1$, provided that one such twist exists. The signed square-free parameters $d$ are ordered by absolute value. If no such twist exists, the product of the central values vanishes for every $d$. The argument extends to any fixed finite family, with prescribed local conditions, and to prescribed patterns of root numbers under the corresponding analytic rank hypotheses. Granting the analytic density theorem announced by OpenAI, these conclusions hold for arbitrary elliptic curves over $\Q$. Independently, the non-vanishing statements hold for curves with complex multiplication or abelian two-division field, by results of Smith, Monsky, and Burungale and Tian. We give applications to toric periods, Heegner points, rational twists over multiquadratic fields, and tilings of the equilateral triangle.
\end{abstract}

\maketitle

\tableofcontents

\section{Introduction}

\subsection{The simultaneous non-vanishing problem}

\begin{para}\label{intro:problem}
Let $E$ be an elliptic curve over $\Q$. For a non-zero square-free integer $d$ let $E^{(d)}$ be the quadratic twist of $E$ by $d$, and $L(E^{(d)},s)$ its Hasse--Weil $L$-function, in the arithmetic normalization in which the centre of symmetry is $s=1$. The functional equation has a sign $w(E^{(d)})=\pm1$, the root number, and $L(E^{(d)},1)=0$ whenever $w(E^{(d)})=-1$. The density form of Goldfeld's conjecture \cite{Gol} predicts that the central value is non-zero for almost all twists with root number $+1$.

Non-vanishing theorems for central values of quadratic twists go back to Waldspurger \cite{Wal1,Wal2}. Friedberg and Hoffstein \cite{FH} give such a theorem over number fields, with prescribed local behaviour. For modular forms over $\Q$, Bump, Friedberg and Hoffstein \cite{BFH} and Murty and Murty \cite{MM} proved non-vanishing theorems for central derivatives. One motivation was Kolyvagin's work on Mordell--Weil and Tate--Shafarevich groups \cite{Kol,Kol2}. In the classical Heegner-point argument for a curve $E$ of analytic rank at most one, one chooses an imaginary quadratic field $K$ in which all primes of bad reduction split, and for which the twist of $E$ by $K$ has analytic rank one if $E$ has analytic rank zero, and zero if $E$ has analytic rank one. By the formula of Gross and Zagier \cite{GZ} the Heegner point of $E$ over $K$ then has infinite order, and the Euler system built on it is non-trivial.
\end{para}

\begin{para}\label{intro:folklore}
For two curves $E_1,E_2$ one may ask how often \emph{both} central values are non-zero. This can only happen for twists at which both root numbers are $+1$, and such twists need not exist. When the two positive signs do occur together, even the existence of one twist with both central values non-zero is a well-known problem, and appears in several forms in the literature. Chinta, Friedberg and Hoffstein noted that, for two independent holomorphic forms on $\mathrm{GL}_2$, it was not known whether a single quadratic twist makes both central values non-zero \cite[\S2.1]{CFH}. Hoffstein and Kontorovich state that their method cannot yet decide whether two forms on $\mathrm{GL}_2$, each with positive sign in its functional equation, have simultaneously non-vanishing quadratic twists \cite[\S1.4]{HK}, and Hoffstein and Lee ask whether a quadratic character with both central values non-zero always exists \cite[\S1]{HL}. Over function fields, Bui, Florea, Keating and Roditty-Gershon propose studying the average of the products $L(E_1\otimes\chi_D,\tfrac12)\,L(E_2\otimes\chi_D,\tfrac12)$ for distinct curves; an asymptotic formula with a non-zero main term would give simultaneous non-vanishing \cite[\S1]{BFKR}.

Let us indicate where the difficulty lies. The product of the two $L$-functions is the standard $L$-function of the isobaric sum of the two representations, which lives on $\mathrm{GL}_4$. For the double Dirichlet series formed with the quadratic twists of a form of degree at least four, the functional equations generate an infinite group, and the continuation needed at the central point is not available \cite[\S1.4]{HK}; see \cite{BFH2,DGH,CFH} for the method. Likewise, Huang notes that the conjectured asymptotic formula for the first moment of the products of the two central values remains out of reach \cite{Hua}. What the method does give is simultaneous non-vanishing for two forms on $\mathrm{GL}_2$ at points with $\Re(s)>3/4$ in the unitary normalization \cite[Theorem~6.1]{CFH}, and, in the degree-three case of a form on $\mathrm{GL}_2$ and a Dirichlet character, at the centre under the hypotheses of \cite[Corollary~1.25(3)]{HK}.

For a pair of cuspidal representations of $\mathrm{GL}_2$ over a number field, Anandavardhanan and Prasad consider a quadratic character whose twist of each self-dual member of the pair has root number $+1$. They conjecture simultaneous non-vanishing for infinitely many quadratic characters agreeing with it at any fixed finite set of places \cite[Conjecture~1.3]{AP}.

Several partial results are known. For two cuspidal Hecke eigenforms of level one, Munshi proved that one quadratic twist with both central values non-zero gives infinitely many such twists \cite{Mun}. For two weight-two newforms of common odd square-free level $N$, Jha, Juyal and Pandey obtained an analogous result when the initial non-vanishing twist has fundamental discriminant prime to $N$ \cite{JJP}. For elliptic curves with non-zero central values, Kriz and Nordentoft \cite[Theorem~1.2]{KN} give a quantitative lower bound for simultaneous quadratic non-vanishing if a positive proportion of good primes $\ell$ have $\#E_i(\mathbf F_\ell)$ odd for every $i$. For two curves, Fischer and Nordentoft \cite[Theorem~1.3]{FN} give such a bound, again assuming that both original central values are non-zero, when both mod~$2$ representations are absolutely irreducible.
\end{para}

\begin{para}\label{intro:thisnote}
The purpose of this note is to point out that Goldfeld's conjecture, which concerns one curve at a time, settles the simultaneous problem, and in a strong form: once a common twist with both root numbers $+1$ exists, both central values are non-zero for almost all such twists (\cref{thm:goldfeld}). The deduction is short. It rests on the periodicity of root numbers in twist families, which shows that the twists with both signs positive have positive lower density as soon as one of them exists; a set of twists of density zero is then negligible among them.

OpenAI has announced the density form of Goldfeld's conjecture for every elliptic curve over $\Q$ \cite[Theorem~1.2]{OA}. Granting that theorem, the simultaneous density statements apply to arbitrary curves whenever the prescribed signs occur. Independently of \cite{OA}, the work of Smith \cite{Smith} and of Burungale and Tian \cite{BT-CM,BT-abelian} makes the statements on non-vanishing unconditional for curves with complex multiplication or abelian two-division field (\cref{thm:uncond}).
\end{para}

\subsection{Main results}

\begin{para}\label{intro:notation}
\emph{Notation for the statements.} For an elliptic curve $A$ over $\Q$ write
\[r_{\rm an}(A)=\operatorname{ord}_{s=1}L(A,s),\qquad w(A)\in\{+1,-1\}\]
for its analytic rank and its root number. For $X\ge1$ and a pair of elliptic curves $E_1,E_2$ over $\Q$ put
\begin{align*}
\D(X)&=\{d\in\Z:\ 0<|d|\le X,\ d\text{ square-free}\},\\
\D^{++}(X)&=\{d\in\D(X):\ w(E_1^{(d)})=w(E_2^{(d)})=+1\}.
\end{align*}
The integer $d=1$, which gives the trivial twist, is included.
\end{para}

\begin{thm}\label{thm:goldfeld}
Let $E_1,E_2$ be elliptic curves over $\Q$. Assume that, for each of $E_1$ and $E_2$, the twists of analytic rank zero have density $1/2$ in $\D(X)$ as $X\to\infty$. Suppose that there is a non-zero square-free integer $d_0$ with $w(E_1^{(d_0)})=w(E_2^{(d_0)})=+1$. Then
\[\lim_{X\to\infty}\frac{\#\{d\in\D^{++}(X):\ L(E_1^{(d)},1)\,L(E_2^{(d)},1)\ne0\}}{\#\D^{++}(X)}=1 .\]
In particular, the product is non-zero for infinitely many square-free $d$. The curves $E_1$ and $E_2$ may be equal or isogenous.
\end{thm}

\begin{thm}\label{thm:uncond}
Let $E_1,E_2$ be elliptic curves over $\Q$. Suppose that each of $E_1,E_2$ either has complex multiplication or has abelian two-division field $\Q(E_i[2])$; the two curves may satisfy different alternatives. Suppose that there is a non-zero square-free integer $d_0$ with $w(E_1^{(d_0)})=w(E_2^{(d_0)})=+1$. Then the conclusion of \cref{thm:goldfeld} holds, with no assumption on the density of the twists of analytic rank zero.
\end{thm}

\begin{rem}\label{rem:goldfeld}
The hypothesis of \cref{thm:goldfeld} is the rank-zero part of Goldfeld's conjecture \cite{Gol} for $E_1$ and for $E_2$, in the ordering of the signed square-free parameters by absolute value. If the conclusion is to hold for every pair, the rank-zero density is also necessary for every curve, as one sees by taking $E_1=E_2=E$ (\cref{rem:equivalent}).

The density form of Goldfeld's conjecture in this ordering, namely
\[\lim_{X\to\infty}\frac{\#\{d\in\D(X):\ r_{\rm an}(E^{(d)})=j\}}{\#\D(X)}=\frac12\qquad(j=0,1)\]
for every elliptic curve $E$ over $\Q$, is stated as Theorem~1.2 of the preprint \cite{OA}. Granting that theorem, the hypothesis of \cref{thm:goldfeld} holds for every elliptic curve over $\Q$, and so do the hypotheses on analytic ranks in \cref{cor:finite} and in \cref{prop:local,prop:signs}. All these statements then hold for arbitrary curves, the only assumption being the existence of the twist $d_0$. We have kept the densities as explicit hypotheses, so that the statements can be read independently of \cite{OA}. The proof of \cref{thm:uncond} rests on the results recalled in \cref{bg:selmer} and does not depend on \cite{OA}.
\end{rem}

\begin{para}\label{intro:inputs}
\cref{thm:uncond} assumes no conjecture. Its proof combines three results, recalled in \cref{bg:selmer}: Monsky's parity theorem \cite{Monsky}, Smith's theorem on the distribution of $2^\infty$-Selmer coranks in quadratic twist families \cite{Smith}, and the rank-zero $2$-converse theorems of Burungale and Tian \cite{BT-CM,BT-abelian}. Two of these are at present available only as preprints: \cref{thm:uncond} depends on \cite{Smith} for all curves, and on \cite{BT-abelian} for the curves without complex multiplication.

For a single curve $E$ with complex multiplication or abelian two-division field, the same three results show that the twists of $E$ with root number $+1$ and vanishing central value have density zero (\cref{prop:unconditional}). This is the rank-zero part of Goldfeld's conjecture for $E$. For $y^2=x^3-x$ and positive twists it is \cite[Theorem~1.2]{BT-CM}, and for curves with abelian two-division field it is \cite[Corollary~1.1]{BT-abelian}. For a general curve with complex multiplication it follows in the same way from the $2$-converse of \cite{BT-CM} and the distribution theorem of \cite{Smith}; we include the short proof.
\end{para}

\begin{para}\label{intro:d0}
The hypothesis on $d_0$ is necessary, also within the scope of \cref{thm:uncond}. For example, the curves $y^2=x^3-91x+182$ and $y^2=x^3-91x-182$ have opposite root numbers after every common twist \cite[Examples~3.21 and~3.23]{CKD}. Their product of central values therefore vanishes for every $d$. Both cubics are Eisenstein at $7$ and have discriminant $4\cdot91^3-27\cdot182^2=1456^2$, so both curves have cyclic cubic two-division field and satisfy the hypothesis of \cref{thm:uncond} on two-division fields. More generally, for every $E/\Q$ one can choose a negative square-free $t$, prime to $2N_E$, such that every prime of bad reduction splits in $\Q(\sqrt t)$, where $N_E$ is the conductor of $E$. The involution $d\mapsto td$ on square classes then gives $w(E^{(td)})=-w(E^{(d)})$ for every $d$, so the pair $E,E^{(t)}$ has the same obstruction \cite[proof of Theorem~2.13(ii)]{CKD}.

For a given pair, the existence of a twist with both signs positive can be checked in finitely many residue classes, since $d\mapsto w(E_i^{(d)})$ is periodic on the square-free integers of each sign (\cref{bg:periodic}). Note that in \cref{thm:goldfeld} and \cref{thm:uncond} only the two root numbers are prescribed at $d_0$: the central values at $d_0$ itself are allowed to vanish (\cref{rem:d0}).
\end{para}

\begin{para}\label{intro:extensions}
\cref{thm:goldfeld} and \cref{thm:uncond} extend in three directions.

First, they extend to any fixed finite family of curves (\cref{cor:finite}).

Second, they extend to twists whose quadratic characters agree with that of $d_0$ at any fixed finite set of places (\cref{prop:local}).

Third, under the rank-one part of Goldfeld's conjecture they extend to prescribed patterns of root numbers (\cref{prop:signs}): for instance, to the twists at which $L(E_1^{(d)},s)$ does not vanish at $s=1$ while $L(E_2^{(d)},s)$ has a simple zero there. In this mixed direction there are unconditional results of a different kind. Huang obtained infinitely many twists at which the first curve has rank zero and the second has rank one, when both conductors are prime to $6$ and the original curves have root numbers $+1$ and $-1$, respectively \cite[Theorem~1 and Corollary~1]{Hua}. For two distinct newforms of even weight, odd level and trivial character, Zhou \cite[Theorem~1.1]{Zho} evaluated a moment of two central derivatives with both twist signs negative.
\end{para}

\subsection{Applications}

\begin{para}\label{intro:applications}
\cref{sec:applications} contains five applications. We summarize them here; the precise statements and the proofs are given there.
\begin{enumerate}[\rm(1)]
\item \emph{The density of simultaneous non-vanishing.} For two curves as in \cref{thm:goldfeld} or \cref{thm:uncond}, the twists at which both central values are non-zero have a density $\delta(E_1,E_2)$, equal to the density of the twists with both root numbers $+1$ (\cref{cor:density}). This number plays for the abelian surface $E_1\times E_2$ the role of the constant $1/2$ in Goldfeld's conjecture. It equals $1/2$ when $E_1=E_2$, and $0$ for the pairs of \cref{intro:d0}.
\item \emph{Toric periods.} For two elliptic curves over $\Q$, \cref{prop:local} gives the conclusion of the conjecture of Anandavardhanan and Prasad recalled in \cref{intro:folklore}, with all the prescribed local conditions. In \cref{app:periods} we explain what this yields for their local--global principle for toric periods.
\item \emph{Heegner points.} Let $E_1,\ldots,E_r$ be curves of analytic rank one satisfying the hypotheses of \cref{cor:finite}. For almost all imaginary quadratic fields $K$ in which the primes dividing the conductors split, the Heegner points of $E_1,\ldots,E_r$ over $K$ are simultaneously of infinite order (\cref{cor:heegner}).
\item \emph{Rational twists over a multiquadratic field.} Let $E$ be a curve of conductor $N_E$ satisfying the hypotheses of \cref{cor:finite}, and let $F$ be a totally real multiquadratic field of degree greater than one in which the primes dividing $2N_E$ split completely. Every twist $E^{(d)}$ by a rational $d$ has root number $+1$ over $F$, yet the central value $L(E^{(d)}/F,1)$ is non-zero for a set of $d$ of density exactly $1/2$ (\cref{cor:multiquadratic}).
\item \emph{Tilings of the equilateral triangle.} The positive square-free integers $d$ such that an equilateral triangle can be divided into $dk^2$ congruent triangles for some $k$ have density $17/24$ under the rank-one part of Goldfeld's conjecture for the curve $y^2=x(x-1)(x+3)$, and upper density at most $17/24$ with no conjecture assumed (\cref{cor:tilings}).
\end{enumerate}
\end{para}

\subsection{Outline of the argument}

\begin{para}\label{intro:outline}
Root-number periodicity and a square-free sieve give a progression containing at least $cX$ twists up to $X$ with both signs positive (\cref{cor:signs}). Under the hypothesis of \cref{thm:goldfeld}, each curve has only $o(X)$ twists up to $X$ with root number $+1$ and vanishing central value (\cref{lem:onecurve}): the rank-zero twists lie among the positive-sign twists, and both sets have density $1/2$. Removing the exceptions for both curves gives the asserted relative density.

For each curve $E$ of \cref{thm:uncond} the same estimate holds without hypothesis (\cref{prop:unconditional}). Indeed, by Smith's theorem \cite{Smith} all but $o(X)$ twists have $2^\infty$-Selmer corank at most one. By Monsky's parity theorem the corank is then zero when the root number is $+1$, and the $2$-converse theorems of Burungale and Tian \cite{BT-CM,BT-abelian} give a non-zero central value.

Finite families, prescribed local conditions and prescribed root numbers are treated in \cref{sec:extensions}, and the applications in \cref{sec:applications}.
\end{para}

\subsection{Conventions}

\begin{para}
All elliptic curves are defined over $\Q$. A \emph{square-free integer} is a non-zero integer, positive or negative, not divisible by the square of a prime. Thus $1$ and $-1$ are square-free. Each class in $\Q^\times/\Q^{\times2}$ contains exactly one square-free integer, and we identify the class with this integer. We write $o(X)$ for a quantity whose ratio to $X$ tends to zero as $X\to\infty$, the curves being fixed.

Twists are always ordered by the absolute value of the square-free parameter $d$. A property holds for \emph{almost all} twists in a given set if the proportion of the $d$ in this set with $|d|\le X$ which have the property tends to one as $X\to\infty$.
\end{para}

\section{Background}\label{sec:background}

This section collects the known results on which the argument rests.

\subsection{Quadratic twists and \texorpdfstring{$L$}{L}-functions}

\begin{para}\label{bg:twist}
Let $E$ be given by $y^2=f(x)$ with $f\in\Q[x]$ a cubic without multiple roots. For $d\in\Q^\times$ the \emph{quadratic twist} $E^{(d)}$ is the curve $dy^2=f(x)$. It becomes isomorphic to $E$ over $\Q(\sqrt d)$, by $(x,y)\mapsto(x,y\sqrt d)$, and its isomorphism class over $\Q$ depends only on the class of $d$ in $\Q^\times/\Q^{\times2}$. Two properties of twisting are used in \cref{sec:unconditional}:
\begin{itemize}
\item $E^{(d)}$ and $E$ are isomorphic over $\overline\Q$, so they have the same endomorphism ring over $\overline\Q$; in particular $E^{(d)}$ has complex multiplication if and only if $E$ does.
\item The points of order two of $E^{(d)}$ are the points $(e,0)$ with $f(e)=0$, as for $E$. So $\Q(E^{(d)}[2])=\Q(E[2])$ is the splitting field of $f$, and it is abelian over $\Q$ for $E^{(d)}$ if and only if it is for $E$.
\end{itemize}
\end{para}

\begin{para}\label{bg:Lfunction}
Let $A$ be an elliptic curve over $\Q$ of conductor $N_A$. By the modularity theorem \cite{BCDT}, the completed $L$-function
\[\Lambda(A,s)=N_A^{s/2}(2\pi)^{-s}\Gamma(s)L(A,s)\]
is entire and satisfies the functional equation
\[
\Lambda(A,2-s)=w(A)\,\Lambda(A,s),
\]
where $w(A)=\pm1$ is the root number of $A$. It is the product of the local root numbers of $A$ at all places of $\Q$. The factor $N_A^{s/2}(2\pi)^{-s}\Gamma(s)$ is non-zero at $s=1$. So if $w(A)=-1$, the functional equation at $s=1$ gives $\Lambda(A,1)=0$ and hence $L(A,1)=0$. Equivalently, a curve of analytic rank zero has root number $+1$.
\end{para}

\subsection{Root numbers of twists}

\begin{para}\label{bg:periodic}
\emph{Periodicity} {\rm(Cowland Kellock--Dokchitser \cite[Theorem~2.13(i)]{CKD})}. Let $E$ be an elliptic curve over $\Q$ of conductor $N_E$. The function $d\mapsto w(E^{(d)})$ is periodic on the set of positive square-free integers, and on the set of negative square-free integers, with a period dividing $4N_E^2$. That is, if $d,d'$ are square-free integers of the same sign with $d\equiv d'\bmod 4N_E^2$, then $w(E^{(d)})=w(E^{(d')})$.

No condition of coprimality between $d$ and $N_E$ is imposed here. This is what allows a twist $d_0$ divisible by primes of bad reduction in \cref{thm:goldfeld} and \cref{thm:uncond}. Part~(ii) of the same theorem gives
\[
\lim_{X\to\infty}\frac{\#\{d\in\D(X): w(E^{(d)})=+1\}}{\#\D(X)}=\frac12 .
\]
Here it matters that $\D(X)$ includes both positive and negative $d$.
\end{para}

\subsection{Selmer groups}

\begin{para}\label{bg:selmer}
These results are used in \cref{sec:unconditional}, and again in \cref{rem:patterns} and \cref{sec:applications}. For an elliptic curve $A$ over $\Q$ let $\operatorname{Sel}_{2^\infty}(A/\Q)$ be its $2$-power Selmer group, and
\[s_2(A)=\operatorname{corank}_{\Z_2}\operatorname{Sel}_{2^\infty}(A/\Q) .\]
The Selmer group is a cofinitely generated $\Z_2$-module, so it is finite if and only if $s_2(A)=0$. We quote three results.
\begin{enumerate}[\rm(S1)]
\item \emph{Parity} {\rm(Monsky \cite{Monsky}; see \cite[equation~(1.2)]{Smith})}. For every elliptic curve $A$ over $\Q$,
\[(-1)^{s_2(A)}=w(A) .\]
\item \emph{Distribution of coranks} {\rm(Smith \cite[Theorem~1.1]{Smith})}. For every elliptic curve $E$ over $\Q$ and each $r\in\{0,1\}$,
\[\lim_{H\to\infty}\frac{\#\{d\in\Z:\ 0<|d|\le H,\ s_2(E^{(d)})=r\}}{2H}=\frac12 .\]
Here $d$ runs over all non-zero integers, not only the square-free ones.
\item \emph{Rank-zero $2$-converse} {\rm(Burungale--Tian)}. Let $A$ be an elliptic curve over $\Q$ which has complex multiplication \cite[Theorem~1.1]{BT-CM}, or whose two-division field $\Q(A[2])$ is abelian over $\Q$ \cite[Theorem~A]{BT-abelian}. If $s_2(A)=0$, then $L(A,1)\ne0$.
\end{enumerate}
The CM converse is published. We cite Smith's distribution theorem and the converse for abelian two-division field in their preprint versions.
\end{para}

\section{Twists with two prescribed signs}\label{sec:signs}

The point of this section is that a single twist with both root numbers $+1$ forces a positive proportion of such twists. Throughout the section, $d_0$ is a non-zero square-free integer for which both twists of $E_1,E_2$ have root number $+1$, $N_i$ is the conductor of $E_i$, and
\[M=4\,|d_0|\,N_1^2N_2^2 .\]
\cref{lem:sieve} and its proof are valid for an arbitrary positive integer $M$; in \cref{sec:extensions} the lemma is applied to moduli other than this one.

\subsection{A progression of twists}

\begin{lem}\label{lem:progression}
Let $m$ be a positive square-free integer with $m\equiv1\bmod M$. Then $d=d_0m$ is square-free, and $w(E_1^{(d)})=w(E_2^{(d)})=+1$. Distinct $m$ give distinct $d$.
\end{lem}
\begin{proof}
Since $m\equiv1\bmod M$ and $d_0$ divides $M$, the integer $m$ is prime to $d_0$. A product of two coprime square-free integers is square-free, so $d$ is square-free. It has the sign of $d_0$, because $m>0$. Finally
\[d-d_0=d_0(m-1)\]
is divisible by $M$, hence by $4N_i^2$ for $i=1,2$. So $d$ and $d_0$ are square-free integers of the same sign which are congruent modulo $4N_i^2$, and by \cref{bg:periodic}
\[w(E_i^{(d)})=w(E_i^{(d_0)})=+1\qquad(i=1,2).\]
The last assertion holds because $d_0\ne0$.
\end{proof}

\subsection{Square-free integers in a progression}

\begin{lem}\label{lem:sieve}
For $Y\ge1$ let $S(Y)$ be the number of square-free integers $m$ with $1\le m\le Y$ and $m\equiv1\bmod M$. Then
\[S(Y)\ \ge\ \frac{Y}{4M}-\sqrt Y-1 .\]
\end{lem}
\begin{proof}
The integers $1\le m\le Y$ with $m\equiv1\bmod M$ are the numbers $1+jM$ with $0\le j\le(Y-1)/M$; there are more than $Y/M-1$ of them. Each is prime to $M$.

Let $m$ be one of them, and suppose that $m$ is not square-free. Then $p^2\mid m$ for some prime $p$, and necessarily $p\le\sqrt Y$ and $p\nmid M$. For a fixed prime $p\nmid M$, the two conditions $m\equiv1\bmod M$ and $m\equiv0\bmod p^2$ define a single residue class modulo $Mp^2$, by the Chinese remainder theorem. At most $Y/(Mp^2)+1$ integers in $[1,Y]$ lie in it. There are at most $\sqrt Y$ primes $p\le\sqrt Y$. Subtracting, we get
\[S(Y)\ \ge\ \frac YM-1-\frac YM\sum_{p}\frac1{p^2}-\sqrt Y .\]
Finally
\[\sum_p\frac1{p^2}\ \le\ \frac14+\sum_{n\ge3}\frac1{n(n-1)}=\frac14+\sum_{n\ge3}\Bigl(\frac1{n-1}-\frac1n\Bigr)=\frac14+\frac12=\frac34 ,\]
which gives the assertion.
\end{proof}

\subsection{Positive lower density}

\begin{cor}\label{cor:signs}
There is $X_0$ such that $\#\D^{++}(X)\ge cX$ for all $X\ge X_0$, where $c=1/(8M|d_0|)$.
\end{cor}
\begin{proof}
Put $Y=X/|d_0|$. By \cref{lem:progression}, the map $m\mapsto d_0m$ is an injection from the set counted by $S(Y)$ into $\D^{++}(X)$, since $|d_0m|\le X$. So by \cref{lem:sieve}
\[\#\D^{++}(X)\ \ge\ S(Y)\ \ge\ \frac{X}{4M|d_0|}-\sqrt X-1 ,\]
and the right-hand side is at least $X/(8M|d_0|)$ as soon as $\sqrt X+1\le X/(8M|d_0|)$, which holds for all large $X$.
\end{proof}

\section{The one-curve estimates}\label{sec:onecurve}

We now bound, for one curve at a time, the number of twists with root number $+1$ at which the central value nevertheless vanishes. This is where the hypotheses of the two main theorems enter: the density hypothesis in \cref{lem:onecurve}, and the results on Selmer groups in \cref{prop:unconditional}.

\subsection{Under the density hypothesis}

\begin{lem}\label{lem:onecurve}
Let $E$ be an elliptic curve over $\Q$ whose twists of analytic rank zero have density $1/2$ in $\D(X)$ as $X\to\infty$. Then
\[\#\{d\in\D(X):\ w(E^{(d)})=+1,\ L(E^{(d)},1)=0\}=o(X) .\]
\end{lem}
\begin{proof}
Every twist of analytic rank zero has root number $+1$ by the functional equation (\cref{bg:Lfunction}). Hence
\begin{align*}
&\#\{d\in\D(X): w(E^{(d)})=+1,\ L(E^{(d)},1)=0\}\\
&\qquad=\#\{d\in\D(X): w(E^{(d)})=+1\}
       -\#\{d\in\D(X): r_{\rm an}(E^{(d)})=0\}.
\end{align*}
After division by $\#\D(X)$, both terms on the right tend to $1/2$, the first by \cref{bg:periodic} and the second by hypothesis. The difference of the two counts is therefore $o(\#\D(X))=o(X)$, since $\#\D(X)\le 2X$.
\end{proof}

\subsection{Complex multiplication or abelian two-division field}\label{sec:unconditional}

\begin{prop}\label{prop:unconditional}
Let $E$ be an elliptic curve over $\Q$ which has complex multiplication or has abelian two-division field. Then
\[\#\{d\in\D(X):\ w(E^{(d)})=+1,\ L(E^{(d)},1)=0\}=o(X) .\]
\end{prop}
\begin{proof}
By {\rm(S2)} of \cref{bg:selmer}, the number of non-zero integers $d$ with $|d|\le X$ and $s_2(E^{(d)})\in\{0,1\}$ is $(1+o(1))\cdot2X$. So the number of non-zero integers $d$ with $|d|\le X$ and $s_2(E^{(d)})\ge2$ is $o(X)$. The square-free integers in this range form a subset, so
\begin{equation}\label{eq:corank}
\#\{d\in\D(X):\ s_2(E^{(d)})\ge2\}=o(X) .
\end{equation}

Now let $d\in\D(X)$ with $w(E^{(d)})=+1$ and $s_2(E^{(d)})\le1$. By the parity theorem {\rm(S1)}, $s_2(E^{(d)})$ is even, so $s_2(E^{(d)})=0$. By \cref{bg:twist}, the twist $E^{(d)}$ has complex multiplication if $E$ does, and has abelian two-division field if $E$ does. So {\rm(S3)} applies to $A=E^{(d)}$ and gives $L(E^{(d)},1)\ne0$.

Consequently every $d$ in the set of the proposition satisfies $s_2(E^{(d)})\ge2$, and the assertion follows from \eqref{eq:corank}.
\end{proof}

\section{Proofs of the main results, and extensions}\label{sec:extensions}

The main theorems follow by combining \cref{sec:signs,sec:onecurve}. The same two steps, a progression of twists with the right root numbers and a count of exceptions, give the three extensions.

\subsection{Proof of \texorpdfstring{\cref{thm:goldfeld} and \cref{thm:uncond}}{the main theorems}}

\begin{proof}
Call a twist $d$ \emph{exceptional} for a curve $E$ if $w(E^{(d)})=+1$ and $L(E^{(d)},1)=0$. Each of $E_1,E_2$ has $o(X)$ exceptional twists in $\D(X)$: by \cref{lem:onecurve} under the hypothesis of \cref{thm:goldfeld}, and by \cref{prop:unconditional} for the curves of \cref{thm:uncond}. Every $d\in\D^{++}(X)$ for which the product vanishes is exceptional for $E_1$ or for $E_2$. The set of these $d$ therefore has $o(X)$ elements. Dividing by $\#\D^{++}(X)\ge cX$ from \cref{cor:signs} gives the asserted limit. The sieve gives at least $cX$ parameters in the progression of \cref{lem:progression}, so even there infinitely many twists have both central values non-zero.
\end{proof}

\begin{rem}\label{rem:equivalent}
Taking $E_1=E_2=E$, the density-one conclusion for all pairs implies relative density one for rank zero among the positive-sign twists of $E$. Since these have density $1/2$ in $\D(X)$ by \cref{bg:periodic}, the assertion for all pairs is equivalent to the rank-zero part of Goldfeld's conjecture in this ordering.

For infinitude alone a weaker estimate suffices. If the lower proportions of twists in $\D^{++}(X)$ with $L(E_1^{(d)},1)\ne0$ and with $L(E_2^{(d)},1)\ne0$ have sum greater than one, inclusion--exclusion gives a positive lower proportion on which both values are non-zero. By \cref{cor:signs} this gives infinitely many common non-zero twists.
\end{rem}

\subsection{A fixed finite family}

\begin{cor}\label{cor:finite}
Let $E_1,\ldots,E_r$ be a fixed family of elliptic curves over $\Q$, with $r\ge1$. Suppose that a single non-zero square-free integer $d_0$ satisfies $w(E_i^{(d_0)})=+1$ for every $i$. Assume that each $E_i$ has complex multiplication, or has abelian two-division field, or is such that its twists of analytic rank zero have density $1/2$ in $\D(X)$ as $X\to\infty$; different curves may satisfy different alternatives. Among the $d\in\D(X)$ for which all $r$ root numbers are $+1$, the proportion for which
\[
\prod_{i=1}^r L(E_i^{(d)},1)\ne0
\]
tends to one. In particular, infinitely many non-trivial parameters $d$ work for all $r$ curves at once.
\end{cor}
\begin{proof}
Let $N_i$ be the conductor of $E_i$ and take $M=4|d_0|\prod_{i=1}^r N_i^2$. For positive square-free $m\equiv1\bmod M$, the integer $d=d_0m$ is square-free and has the same sign and residue modulo $4N_i^2$ as $d_0$ for every $i$. Thus all $r$ signs are positive by \cref{bg:periodic}. Applying \cref{lem:sieve} with $Y=X/|d_0|$ gives at least $cX$ such parameters for some $c>0$ and all large $X$.

For each $E_i$ the positive-sign twists with vanishing central value contribute $o(X)$ exceptions: by \cref{prop:unconditional} if $E_i$ has complex multiplication or abelian two-division field, and by \cref{lem:onecurve} otherwise. Their union has size $o(X)$ because $r$ is fixed. Division by the number of twists with all signs positive completes the proof.
\end{proof}

\subsection{Prescribed local conditions}

\begin{prop}\label{prop:local}
Let $E_1,\ldots,E_r$ and $d_0$ be as in \cref{cor:finite}. Let $S$ be any fixed finite set of places of $\Q$, and write $\chi_d$ for the quadratic character associated to the square class of $d$. Consider the $d\in\D(X)$ with all $r$ root numbers $+1$ for which $\chi_d$ and $\chi_{d_0}$ agree at every place in $S$, that is, for which $d/d_0$ is a square in $\Q_v^\times$ for every $v\in S$. Among these twists the proportion for which all the central values are non-zero tends to one as $X\to\infty$. In particular, infinitely many such twists exist.
\end{prop}
\begin{proof}
Enlarge the modulus $M$ in the proof of \cref{cor:finite} to a multiple of $8$ and of every odd prime in $S$, retaining the original factors. For $d=d_0m$ with $m>0$ square-free and $m\equiv1\bmod M$, the quotient $d/d_0=m$ is a square in $\Q_v^\times$ for every $v\in S$. At an odd prime $p$ this follows from $m\equiv1\bmod p$ and Hensel's lemma, at $2$ from $m\equiv1\bmod 8$, and at the real place from $m>0$. Thus the local characters agree, including at primes dividing $d_0$. The enlarged modulus is still divisible by every $4N_i^2$, so all the root numbers are $+1$ on this progression, by \cref{bg:periodic}. By \cref{lem:sieve} the progression supplies at least $cX$ parameters with $|d|\le X$ for some $c>0$ and all large $X$. The exceptional twists for the fixed family still number $o(X)$ in all of $\D(X)$, which proves the assertion.
\end{proof}

\begin{rem}\label{rem:signs}
If $S$ contains the real place and all primes dividing $2\prod_{i=1}^r N_i$, agreement of the local characters already fixes all the root numbers, by the proof of \cite[Theorem~2.13(i)]{CKD}. That is, if $d$ and $d'$ are square-free integers such that $d/d'$ is a square in $\Q_v^\times$ for every $v\in S$, then $w(E_i^{(d)})=w(E_i^{(d')})$ for every $i$. In that case the condition on the root numbers in \cref{prop:local} holds automatically.
\end{rem}

\begin{para}\label{rem:d0}
The parameter $d_0$ itself can be exceptional even for one curve. For $E:y^2=x^3-x$, the twist by $41$ has root number $+1$ since $41\equiv1\bmod 8$ \cite[Theorem~3.40]{CKD}, and $L(E^{(41)},1)=0$ \cite[Appendix~B.2]{BT-abelian}. The vanishing can also be seen directly. The twist $E^{(41)}$ has the model $y^2=x^3-41^2x$, and $41$ is a congruent number: the right triangle with sides $\frac{40}{3}$, $\frac{123}{20}$, $\frac{881}{60}$ has area $41$. So $E^{(41)}$ has a rational point of infinite order. Since it has complex multiplication by $\Z[i]$, the theorem of Coates and Wiles \cite[Theorem~1]{CW} gives $L(E^{(41)},1)=0$. Thus the hypothesis on $d_0$ in \cref{thm:goldfeld}, \cref{thm:uncond} and \cref{cor:finite} concerns root numbers only; the central values at $d_0$ may vanish.
\end{para}

\subsection{Prescribed root numbers}

\begin{prop}\label{prop:signs}
Let $E_1,\ldots,E_r$ be elliptic curves over $\Q$, with $r\ge1$, and let $\varepsilon_1,\ldots,\varepsilon_r\in\{+1,-1\}$. Suppose that a single non-zero square-free integer $d_0$ satisfies $w(E_i^{(d_0)})=\varepsilon_i$ for every $i$. For each $i$ with $\varepsilon_i=+1$, assume that $E_i$ satisfies one of the three alternatives of \cref{cor:finite}. For each $i$ with $\varepsilon_i=-1$, assume that the twists of $E_i$ of analytic rank one have density $1/2$ in $\D(X)$ as $X\to\infty$. Then among the $d\in\D(X)$ with $w(E_i^{(d)})=\varepsilon_i$ for every $i$, the proportion for which
\[
r_{\rm an}(E_i^{(d)})=\frac{1-\varepsilon_i}{2}\qquad(1\le i\le r)
\]
tends to one. The same holds when one also requires that the twisting characters agree with $\chi_{d_0}$ at every place of a fixed finite set $S$, as in \cref{prop:local}.
\end{prop}
\begin{proof}
Let $N_i$ be the conductor of $E_i$ and $M=4|d_0|\prod_{i=1}^r N_i^2$, as in the proof of \cref{cor:finite}. For positive square-free $m\equiv1\bmod M$ the integer $d=d_0m$ is square-free and has the same sign and residue modulo $4N_i^2$ as $d_0$, so $w(E_i^{(d)})=\varepsilon_i$ for every $i$ by \cref{bg:periodic}. By \cref{lem:sieve} there are at least $cX$ such $d$ with $|d|\le X$, for some $c>0$ and all large $X$.

Let $\varepsilon_i=+1$. Then the $d\in\D(X)$ with $w(E_i^{(d)})=+1$ and $L(E_i^{(d)},1)=0$ number $o(X)$, by \cref{prop:unconditional} or by \cref{lem:onecurve}. Let $\varepsilon_i=-1$. By the functional equation of \cref{bg:Lfunction}, the order of vanishing of $\Lambda(A,s)$ at $s=1$ is even if $w(A)=+1$ and odd if $w(A)=-1$. So every twist of analytic rank one has root number $-1$, and
\begin{align*}
&\#\{d\in\D(X): w(E_i^{(d)})=-1,\ r_{\rm an}(E_i^{(d)})\ne1\}\\
&\qquad=\#\{d\in\D(X): w(E_i^{(d)})=-1\}
       -\#\{d\in\D(X): r_{\rm an}(E_i^{(d)})=1\}.
\end{align*}
After division by $\#\D(X)$, both terms on the right tend to $1/2$, the first by \cref{bg:periodic} and the second by hypothesis. The difference of the two counts is therefore $o(X)$.

The union of these $r$ exceptional sets has size $o(X)$ because $r$ is fixed, and division by the number of twists with the prescribed root numbers gives the first assertion. For the second, enlarge $M$ as in the proof of \cref{prop:local}.
\end{proof}

\begin{rem}\label{rem:patterns}
The density form of Goldfeld's conjecture displayed in \cref{rem:goldfeld} supplies the hypotheses of \cref{prop:signs} for every curve. It therefore determines the analytic ranks of $E_1^{(d)},\ldots,E_r^{(d)}$ for almost all $d$ in each class of twists with prescribed root numbers. For $E_2=E_1^{(m)}$ with $m$ a non-square and for a realized pattern $(\varepsilon_1,\varepsilon_2)=(+1,-1)$ the conclusion is that the $L$-function of $E_1^{(d)}$ over $\Q(\sqrt m)$ has a simple zero at $s=1$ for almost all such $d$. Over $\Q$ the two factors have analytic ranks zero and one, so their Mordell--Weil ranks are zero and one by Gross--Zagier and Kolyvagin \cite{GZ,Kol,Kol2}. The decomposition into the two eigenspaces for $\operatorname{Gal}(\Q(\sqrt m)/\Q)$ then gives rank one over $\Q(\sqrt m)$.

Without any conjecture, the results {\rm(S1)} and {\rm(S2)} of \cref{bg:selmer} give $s_2(E_i^{(d)})=(1-\varepsilon_i)/2$ for every $i$ and almost all $d$ with the prescribed root numbers, for arbitrary curves. Indeed, as in the proof of \cref{prop:unconditional}, all but $o(X)$ twists have $s_2\le1$, and the parity of $s_2$ is given by the root number. For $\varepsilon_i=-1$, a converse from $s_2=1$ to analytic rank one in this generality would supply the analytic conclusion.
\end{rem}

\section{Applications}\label{sec:applications}

In this section the hypotheses on the curves are those of \cref{cor:finite}: each curve has complex multiplication, or has abelian two-division field, or is such that its twists of analytic rank zero have density $1/2$ in $\D(X)$. By \cref{rem:goldfeld}, the third alternative holds for every curve if \cite[Theorem~1.2]{OA} is granted.

\subsection{The density of simultaneous non-vanishing}

\begin{cor}\label{cor:density}
Let $E_1,E_2$ be elliptic curves over $\Q$.
\begin{enumerate}[\rm(i)]
\item The ratio $\#\D^{++}(X)/\#\D(X)$ has a limit $\delta(E_1,E_2)$ as $X\to\infty$.
\item If each of $E_1,E_2$ satisfies one of the three alternatives of \cref{cor:finite}, then
\[
\lim_{X\to\infty}\frac{\#\{d\in\D(X):\ L(E_1^{(d)},1)\,L(E_2^{(d)},1)\ne0\}}{\#\D(X)}=\delta(E_1,E_2) .
\]
\end{enumerate}
\end{cor}
\begin{proof}
(i) Let $N_i$ be the conductor of $E_i$. By \cref{bg:periodic}, the square-free $d$ with $w(E_1^{(d)})=w(E_2^{(d)})=+1$ are those of prescribed sign in certain residue classes modulo $4N_1^2N_2^2$. Each such residue class has a density among square-free integers. Indeed, excluding the multiples of $p^2$ for the primes $p\le B$ leaves a periodic set, and the remaining prime squares exclude at most $2X\sum_{n>B}n^{-2}$ signed integers up to absolute value $X$; one then lets $B$ tend to infinity. Since $\#\D(X)\sim 2X/\zeta(2)$, the ratio $\#\D^{++}(X)/\#\D(X)$ has a limit.

(ii) The product of the two central values vanishes for $d\in\D(X)\setminus\D^{++}(X)$, by \cref{bg:Lfunction}. If no twist has both root numbers $+1$, both sides of the asserted equality are zero. Otherwise \cref{cor:finite} applies with $r=2$: the twists with non-zero product have relative density one in $\D^{++}(X)$, and the assertion follows from (i).
\end{proof}

\begin{para}\label{app:surface}
For the abelian surface $A=E_1\times E_2$ one has $L(A^{(d)},s)=L(E_1^{(d)},s)\,L(E_2^{(d)},s)$. So \cref{cor:density} says that the central value $L(A^{(d)},1)$ is non-zero for a set of twists of density $\delta(E_1,E_2)$. For these twists the Mordell--Weil and Tate--Shafarevich groups of $A^{(d)}$ over $\Q$ are finite, by the theorem of Kolyvagin \cite{Kol} applied to the two factors. Thus $\delta(E_1,E_2)$ plays for $A$ the role of the constant $1/2$ in Goldfeld's conjecture. It equals $1/2$ when $E_1=E_2$, by \cref{bg:periodic}, and $0$ for the pairs of \cref{intro:d0}.
\end{para}

\subsection{Toric periods}

\begin{para}\label{app:periods}
For two elliptic curves over $\Q$, \cref{prop:local} gives the conclusion of \cite[Conjecture~1.3]{AP}, recalled in \cref{intro:folklore}, with all the prescribed local conditions: under the rank-zero density hypothesis in general, and with no hypothesis for curves with complex multiplication or abelian two-division field.

Anandavardhanan and Prasad apply their conjecture to toric periods \cite[Theorem~1.4]{AP}. Let us spell out what \cref{prop:local} gives there. Let $K=\Q(\sqrt m)$ be a quadratic subfield of a quaternion algebra $D$ over $\Q$. Suppose that the representation of $D^\times$ defining the packet in \cite[Theorem~1.4]{AP} transfers to the representation $\Pi$ of $\mathrm{GL}_2$ attached to an elliptic curve $E$ over $\Q$. The two representations used in their proof are $\Pi$ and $\Pi\otimes\omega_K$, where $\omega_K$ is the quadratic character of $K$. These correspond to $E$ and $E^{(m)}$.

Assume the local hypotheses of their theorem, including distinction by the norm-one torus at every place and the condition on a square-integrable component at a place $v_0$. When $v_0$ is a finite place at which $K$ is inert and $D$ is split, their theorem further assumes that the residue characteristic is odd and the component is supercuspidal. Their Lemma~10.1 then supplies a character with both signs positive, and \cref{prop:local} supplies the simultaneous non-vanishing required in their application of Waldspurger's theorem \cite{Wal1}. Thus some cuspidal member of the packet on $\mathrm{SL}_1(D)$ has a non-zero period over the norm-one torus of $K$. If $E$ has complex multiplication or abelian two-division field, its twist $E^{(m)}$ has the same property, so this conclusion is unconditional.
\end{para}

\subsection{Heegner points}

\begin{cor}\label{cor:heegner}
Let $E_1,\ldots,E_r$ be elliptic curves over $\Q$ with root number $-1$ and conductors $N_1,\ldots,N_r$, each satisfying one of the three alternatives of \cref{cor:finite}. Let $\mathcal K$ be the set of imaginary quadratic fields in which every prime dividing $N_1\cdots N_r$ splits, and write its members as $K=\Q(\sqrt d)$ with $d$ negative and square-free.
\begin{enumerate}[\rm(i)]
\item The set $\mathcal K$ is infinite, and for almost all $K\in\mathcal K$ one has $L(E_i^{(d)},1)\ne0$ for every $i$. This holds in the ordering by $|d|$ and also in the ordering by absolute discriminant.
\item Suppose moreover that every $E_i$ has analytic rank one. For each $i$ take a modular parametrization $X_0(N_i)\to E_i$ sending the cusp $\infty$ to the origin, and let $y_{K,i}\in E_i(K)$ be the trace to $K$ of the image of a Heegner point of conductor one, defined over the Hilbert class field of $K$. Then for almost all $K\in\mathcal K$ the points $y_{K,1},\ldots,y_{K,r}$ all have infinite order.
\end{enumerate}
\end{cor}
\begin{proof}
(i) Let $p\equiv-1\pmod{8N_1\cdots N_r}$ be a prime; there are infinitely many by Dirichlet's theorem. Then $d=-p$ is congruent to $1$ modulo $8$ and modulo every odd prime dividing $N_1\cdots N_r$, so every prime dividing $2N_1\cdots N_r$ splits in $\Q(\sqrt{-p})$. Hence $\mathcal K$ is infinite.

Let $K=\Q(\sqrt d)$ be in $\mathcal K$. The $L$-function $L(E_i/K,s)=L(E_i,s)\,L(E_i^{(d)},s)$ has root number $-1$. Indeed, at each prime dividing $N_i$ the two local signs above it are equal by \cite[Lemma~2.8]{CKD}, every other finite place has good reduction, and the unique complex place contributes $-1$. Since $w(E_i)=-1$, this gives $w(E_i^{(d)})=+1$ for every $i$.

Fix one field $\Q(\sqrt{d_0})$ in $\mathcal K$, and let $S$ consist of the real place and the primes dividing $N_1\cdots N_r$. A square-free integer $d$ gives a field in $\mathcal K$ if and only if $d<0$ and $d$ is a square in $\Q_p^\times$ for every prime $p$ in $S$. Since $d_0$ has these properties, this holds if and only if $d/d_0$ is a square in $\Q_v^\times$ for every $v\in S$, that is, if and only if $\chi_d$ agrees with $\chi_{d_0}$ at every place in $S$. So \cref{prop:local} applies, the condition on the root numbers being automatically satisfied. It gives $L(E_i^{(d)},1)\ne0$ for all $i$, for almost all $K\in\mathcal K$ in the ordering by $|d|$. The same holds in the ordering by absolute discriminant, since $|d|\le|\operatorname{disc}K|\le4|d|$ and the family counted up to $|d|\le X$ has size $\gg X$.

(ii) For the fields of (i) we have $L'(E_i/K,1)=L'(E_i,1)\,L(E_i^{(d)},1)\ne0$ for every $i$. The point $y_{K,i}$ then has infinite order, by the Gross--Zagier formula \cite{GZ,YZZ} in the form of \cite[Theorem~1.1]{CST}.
\end{proof}

\begin{para}
\cref{cor:heegner} is a density-one form, for several curves at once, of the choice of the auxiliary field in the classical argument recalled in \cref{intro:problem}, for curves of analytic rank one. For curves of analytic rank zero one needs twists with a simple zero instead \cite{BFH,MM}; \cref{prop:signs} gives a density-one statement of this kind under the rank-one part of Goldfeld's conjecture.
\end{para}

\subsection{Rational twists over a multiquadratic field}

\begin{cor}\label{cor:multiquadratic}
Let $E$ be an elliptic curve over $\Q$ of conductor $N_E$ which satisfies one of the three alternatives of \cref{cor:finite}. Let $F/\Q$ be a totally real multiquadratic extension of degree greater than one in which every prime dividing $2N_E$ splits completely. Let $d$ run over the square-free integers.
\begin{enumerate}[\rm(i)]
\item The root number of $E^{(d)}$ over $F$ is $+1$ for every $d$.
\item If $w(E^{(d)})=-1$, then $L(E^{(d)}/F,s)$ vanishes at $s=1$ to order at least $[F:\Q]$.
\item For almost all $d$ with $w(E^{(d)})=+1$ one has $L(E^{(d)}/F,1)\ne0$.
\end{enumerate}
In particular, $L(E^{(d)}/F,1)\ne0$ for a set of $d$ of density exactly $1/2$ in $\D(X)$, although all the root numbers over $F$ are $+1$.
\end{cor}
\begin{proof}
Let $T$ consist of $1$ and the square-free integers $t$ defining the quadratic subfields of $F$, so that $\#T=[F:\Q]$. Artin formalism gives
\[
L(E^{(d)}/F,s)=\prod_{t\in T}L(E^{(dt)},s) ,
\]
because the regular representation of $\operatorname{Gal}(F/\Q)$ contains each of its characters once \cite{DEW}. Here $E^{(dt)}$ is the twist by the square-free representative of $dt$.

Every $t\in T$ is a square in $\Q_v^\times$ at the real place and at the primes dividing $2N_E$. By the local description in \cref{rem:signs}, applied to the single curve $E$, all the factors therefore have the same root number: $w(E^{(dt)})=w(E^{(d)})$ for every $t\in T$. This gives (i), since the root number over $F$ is $w(E^{(d)})^{[F:\Q]}$ and $[F:\Q]$ is even. It also gives (ii): if $w(E^{(d)})=-1$, each of the $[F:\Q]$ factors vanishes at $s=1$.

For (iii), consider the family of the curves $E^{(t)}$, $t\in T$. Their twists by $d$ are the curves $E^{(dt)}$, and by the preceding paragraph the $d$ at which all of them have root number $+1$ are exactly the $d$ with $w(E^{(d)})=+1$; such $d$ exist by \cref{bg:periodic}. So (iii) follows from \cref{cor:finite}, once we know that every $E^{(t)}$ satisfies one of the three alternatives. If $E$ has complex multiplication or abelian two-division field, so has $E^{(t)}$, by \cref{bg:twist}. Suppose instead that the twists of $E$ of analytic rank zero have density $1/2$. Multiplication by $t$ permutes the rational square classes, and for $|d|\le X$ the square-free representative of $dt$ has absolute value at most $|t|X$. So the $o(X)$ bound of \cref{lem:onecurve} for $E$ gives the same bound for $E^{(t)}$. By \cref{bg:periodic} the twists of $E^{(t)}$ of analytic rank zero then have density $1/2$ as well.

Finally, $w(E^{(d)})=+1$ for a set of $d$ of density $1/2$, by \cref{bg:periodic}. So the last assertion follows from (ii) and (iii).
\end{proof}

\subsection{Tilings of the equilateral triangle}

\begin{para}\label{app:flpt}
Let $E$ be the curve $y^2=x(x-1)(x+3)$, and consider the pair $E$, $E^{(-1)}$, whose twists by $d$ are $E^{(d)}$ and $E^{(-d)}$. Both curves have full rational two-torsion and good reduction outside $\{2,3\}$. In particular \cref{thm:uncond} applies to this pair.

Feng, Liu, Pan and Tian proved that both analytic Tate--Shafarevich orders are odd, and in particular both central values are non-zero, for a set of positive square-free $d\equiv7\bmod24$ of relative limit density $0.144394\ldots$ within this congruence class \cite[Theorem~B and the comparison immediately preceding it]{FLPT}; see also \cite[Theorem~6.4]{BT-tiling}. Here one first lets the size bound tend to infinity with the number of prime factors fixed, then lets the number of prime factors tend to infinity. The positivity and congruence conditions prescribe the square class of $7$ at $2$, $3$ and the real place. By \cite[Lemma~A.4]{FLPT}, $w(E^{(7)})=w(E^{(-7)})=+1$, so in \cref{prop:local} we may take $d_0=7$ and $S=\{2,3,\infty\}$. By \cref{rem:signs} both root numbers are $+1$ for every positive square-free $d\equiv7\bmod24$, and by \cref{prop:local} the two central values are simultaneously non-zero for almost all of these $d$.

The same reasoning treats all residue classes at once, and it has a geometric consequence. By a theorem of Laczkovich \cite[Theorem~1.1]{Lac} and the torsion calculation \cite[Lemma~A.3]{FLPT}, for a square-free integer $d>3$ an equilateral triangle can be divided into $dk^2$ congruent triangles for some integer $k\ge1$ if and only if one of the curves $E^{(d)}$, $E^{(-d)}$ has positive Mordell--Weil rank. Following \cite{FLPT}, we call such $d$ \emph{tiling numbers}.
\end{para}

\begin{cor}\label{cor:tilings}
Let $E$ be the curve $y^2=x(x-1)(x+3)$. In the following statements $d$ runs over the positive square-free integers, ordered by size, and densities are taken among them.
\begin{enumerate}[\rm(i)]
\item The central values $L(E^{(d)},1)$ and $L(E^{(-d)},1)$ are both non-zero for almost all $d\equiv1,2,3,7,14\bmod24$, and at least one of them vanishes for every other $d$. The $d$ at which both are non-zero have density $7/24$.
\item The $d$ which are not tiling numbers have lower density at least $7/24$.
\item If the twists of $E$ of analytic rank one have density $1/2$ in $\D(X)$, then the tiling numbers have density exactly $17/24$.
\end{enumerate}
\end{cor}
\begin{proof}
(i) By the table in \cite[Lemma~A.4]{FLPT}, the root numbers $w(E^{(d)})$ and $w(E^{(-d)})$ are both $+1$ exactly for the positive square-free $d$ in the five classes $1,2,3,7,14\bmod24$. For every other $d$ one of the two central values vanishes. In the five classes, \cref{thm:uncond} shows that both central values are non-zero for almost all $d$: the exceptional $d$ with $|d|\le X$ number $o(X)$, while each of these classes contains $\gg X$ positive square-free integers up to $X$.

It remains to compute the density of the five classes. Of the $48$ residue classes modulo $72$ divisible by neither $4$ nor $9$, fourteen lie over these five classes: each of $1,2,7,14$ has three lifts, and $3$ has two, because $27$ is divisible by $9$. All $48$ classes have the same density among square-free integers, by the sieve in the proof of \cref{cor:density} and the Chinese remainder theorem at the primes $p\ge5$. So the five classes have density $14/48=7/24$.

(ii) Let $d>3$ be one of the integers of (i) at which both central values are non-zero. By Kolyvagin's theorem \cite{Kol}, both $E^{(d)}$ and $E^{(-d)}$ have Mordell--Weil rank zero, so $d$ is not a tiling number.

(iii) The twists of $E^{(-1)}$ are those of $E$ with $d$ replaced by $-d$, so $E^{(-1)}$ satisfies the same hypothesis as $E$. Consider a residue class modulo $24$ other than the five classes of (i), and let $(\varepsilon_1,\varepsilon_2)$ be the pair of root numbers which it prescribes, according to the same table; at least one of them is $-1$. By \cref{prop:signs}, applied to the pair $E$, $E^{(-1)}$, for almost all $d$ in this class one of the curves $E^{(d)}$, $E^{(-d)}$ has analytic rank one. Its Mordell--Weil rank is then one, by the theorem of Gross--Zagier and Kolyvagin \cite{GZ,Kol2}, so $d$ is a tiling number. Thus almost all $d$ outside the five classes are tiling numbers, and by (ii) almost all $d$ in the five classes are not. The tiling numbers therefore have density $1-7/24=17/24$.
\end{proof}

\begin{para}
Part (ii) of \cref{cor:tilings} also follows directly from {\rm(S1)} and {\rm(S2)} of \cref{bg:selmer}, since the Mordell--Weil rank is at most the Selmer corank. Part (i) uses the rank-zero converse to obtain non-vanishing of central values; part (iii) also uses the rank-one density hypothesis to obtain the exact density of tiling numbers.
\end{para}

\medskip
\noindent\emph{Acknowledgements.} The author is grateful to Sol Friedberg, who asked whether the result for two elliptic curves holds for three or more; \cref{cor:finite} and the statements built on it were written in answer to his question. The author also thanks George-C\u{a}t\u{a}lin \textcommabelow{T}urca\textcommabelow{s} for formalizing the main arguments of this paper in the Lean theorem prover.

\medskip
\noindent\emph{Disclosure.} The author used ChatGPT (OpenAI) and Claude (Anthropic) to help check the arguments, locate references and revise the exposition.

\end{document}